\documentclass[12pt]{amsart}
\usepackage{verbatim}
\usepackage[mathscr]{eucal}
\usepackage{amscd}
\usepackage{amsthm}
\usepackage{enumerate}
\usepackage{comment}
\usepackage{url}
\usepackage{color}
\usepackage{mathtools,amssymb}
\usepackage[titletoc]{appendix}
\usepackage{hyperref}
\usepackage[margin=1in]{geometry}
\usepackage[foot]{amsaddr}

\newtheorem{theorem}{Theorem}[section]
\newtheorem{lemma}[theorem]{Lemma}
\newtheorem{corollary}[theorem]{Corollary}

\newtheorem{fact}[theorem]{Fact}

\newtheoremstyle{claimstyle}
  {}{}{\itshape}{}{\normalfont\itshape}{.}{ }
  {\thmname{#1}\thmnumber{ #2}\thmnote{ (#3)}}

\begingroup
  \theoremstyle{claimstyle}
  \newtheorem{claim}{Claim}[theorem]
\endgroup

\newenvironment{claimproof}
  {%
   \begin{proof}}
  {\end{proof}}

\theoremstyle{definition}

\newtheorem{definition}[theorem]{Definition}
\newtheorem{remark}[theorem]{Remark}

\newtheorem{question}[theorem]{Question}

\def\P{\mathbb{P}}
\def\A{\mathbb{A}}
\def\F{\mathbb{F}}

\def\cF{\mathcal{F}}

\newcommand{\seq}{\subseteq}

\def\Tr{\operatorname{Tr}}
\def\Gal{\operatorname{Gal}}

\newcommand{\clqedsym}{\dashv_{\text{\scriptsize claim}}}
\newcommand{\clqed}{%
  \ifmmode
    \eqno{\clqedsym}%
  \else
    \hfill$\clqedsym$%
  \fi
}

\numberwithin{equation}{section}

\usepackage{refcount}

\newcounter{savedequation}

\title{A solution to the Erd\H{o}s-Evans-Welsh problem}

\author{G. Conant}
\address{\scriptsize Department of Mathematics, Statistics, and Computer Science\\
University of Illinois Chicago
}
\email{gconant@uic.edu}

\author{J. Freitag}
\email{jfreitag@uic.edu}

\author{D. Mubayi}
\email{mubayi@uic.edu}

\author{C. Terry}
\email{caterry@uic.edu}

\date{December 5, 2026}

\begin{document}
\begin{abstract}
We prove that any finite partial plane  embeds in a finite projective plane. This answers a question asked by Evans in 1960,  Welsh in 1976, and Erd\H{o}s in 1979. 

The proof also confirms a stronger conjecture of Moorhouse and Williford from 2009. Via work of the first author and Kruckman, we obtain a prime model for the   theory of existentially closed projective planes. The proof of the main result was found with ChatGPT and uses a semifield construction due to Kantor and Williams.
\end{abstract}

\maketitle

\section{Introduction}

The following question was asked by Evans in 1960 \cite[p. 960]{Evans1960} and  Erd\H{o}s in 1979 \cite[\S 6, Problem II]{Erdos1979}. A version for finite  matroids was asked by  Welsh  \cite{Welsh1976} in 1976 (see Section \ref{sec:Welsh}).

\begin{question}\label{ques:EW}
Does every finite partial plane embed in a finite projective plane?
\end{question}

See Section \ref{sec:planes} for the definitions of partial planes, projective planes, and embeddings. As an early precedent for Question \ref{ques:EW}, we recall that any finite partial plane embeds in a possibly infinite projective plane using a construction of Hall \cite{Hall1943} from 1943.

Previous progress toward an answer to Question \ref{ques:EW} includes:
\begin{enumerate}[$(1)$]
\item Wanner and Ziegler \cite{WannerZiegler1991} (1991): Every finite simple rank-three matroid has
a finite rank-three extension containing a triangle such that every other
line meets all three sides.
\item Moorhouse and Williford \cite{MW} (2009): Every finite partial plane  embeds
in a finite translation net.
\item Caliskan and Moorhouse \cite{CaliskanMoorhouse2011} (2011): There is a finite partial plane that does not embed in any ordinary Hughes plane.
\item Nation and Seffrood \cite{NationSeffrood2011} (2011): Of the 105  dual linear
spaces generated by a failure of Desargues' theorem, exactly 100  embed in
the Hall plane of order $9$.
\end{enumerate}

In \cite{CK}, the first author and Kruckman showed that Question \ref{ques:EW} has a positive answer if and only if  the complete first-order theory of existentially closed projective planes has a prime model.
We also note a 1997 result of Kalhoff \cite{Kalhoff1997}, which shows that every finite partial plane  embeds in the affine plane coordinatized by a possibly infinite semifield. Our main result answers Question \ref{ques:EW} and takes a similar form:

\begin{theorem}\label{thm:main}
Every finite partial plane  embeds in an affine plane coordinatized by a finite semifield of characteristic $2$.
\end{theorem}

Affine planes coordinatized by semifields are described in Section \ref{sec:semi}. Theorem \ref{thm:main} provides a positive answer to Question \ref{ques:EW} since any affine plane strongly embeds in its projective completion (see Remark \ref{rem:proj}). 

The proof of Theorem \ref{thm:main} makes crucial use of a semifield construction due to Kantor and Williams \cite{KW}, which we describe in Section \ref{sec:KW}. This construction was developed in order to  exhibit super-polynomial growth for the number of affine planes coordinatized by semifields; more precisely, they show  that for any integer $d>0$, there are infinitely many integers $q>0$ admitting at least $q^d$ such  affine planes of order $q$. Our main result shows that, in fact, these semifields produce a family of affine planes that is universal in the sense of admitting embeddings from any finite partial plane. 

The proof also follows a strategy similar to that of Kalhoff's  embedding of finite partial planes in  affine planes of infinite semifields \cite{Kalhoff1997}. In particular, Kalhoff codes incidences of a partial plane using products in a countable division algebra. Here we will show that a similar coding can be carried out in a Kantor-Williams semifield. A key ingredient in the argument is the non-degeneracy of the \emph{trace pairing} $(x,y)\mapsto \Tr_{K/F}(xy)$ where $F\seq K$ is an extension of finite fields (see Section \ref{sec:trace}). Trace pairings are bilinear forms, which draws a parallel between the methods used here and the use, within model theory, of nondegenerate bilinear forms on vector spaces to code arbitrary bipartite graphs. See for instance the proof of \cite[Proposition 5.8]{KantorLiebeckMacpherson1989}. 

The structure of the paper is as follows. In Section \ref{sec:pre}, we list the various ingredients needed for the proof. The proof of Theorem \ref{thm:main} is then given in Section \ref{sec:proof}. Section \ref{sec:app} records several consequences of Theorem \ref{thm:main}, namely:
\begin{enumerate}[$(1)$]
\item the resolution of the equivalent problem for matroids posed by Welsh \cite{Welsh1976},
\item the confirmation of a stronger conjecture of Moorhouse and Williford's \cite{MW}  that every finite partial plane embeds in a finite translation plane, and
\item the existence of a prime model of the theory of existentially closed projective planes (via work of the first author and Kruckman \cite{CK}).
\end{enumerate}

\subsection*{Acknowledgements}
GC was  supported by NSF grant DMS-2452816. JF was supported by NSF grants DMS-2452197 and DMS-2554149. DM was supported by NSF grants DMS-2153576 and DMS-2552740. CT was  supported by NSF CAREER Award DMS-2509647 and a Sloan Research Fellowship. GC, DM, and CT acknowledge OpenAI for providing complimentary access to ChatGPT through the ChatGPT for Academic Researchers program. The authors thank Alex Kruckman for comments on a preliminary draft.

\subsection*{AI Use} The proof of Theorem \ref{thm:main} was found using ChatGPT 6.2 Astra, and was then reorganized and rewritten by the authors. ChatGPT was also used for literature searches and proofreading. All exposition and new terminology introduced in this paper is human generated.

\section{Preliminaries}\label{sec:pre}

\subsection{Planes}\label{sec:planes}

An \emph{incidence structure} is a pair $(P,L)$ where $P$ is a  set of ``points" and $L$ is a collection of subsets  of $P$, called ``lines". We denote the incidence set by
\[
I(P,L)=\{(p,\ell)\in P\times L:p\in \ell\}.
\]
Following Drake and Erd\H{o}s \cite{DrakeErdos1990}, we say that an incidence structure $(P,L)$ is a \emph{partial plane} if any two distinct lines intersect in at most one point.

\begin{definition}$~$
\begin{enumerate}[(1)]

\item An \textbf{affine plane} is a partial plane satisfying the following axioms:
\begin{enumerate}[$(i)$]
\item Every two distinct points are contained in a line.
\item For every line $\ell$ and every point $p$ not on $\ell$, there is exactly one line that contains $p$ and is disjoint from $\ell$.
\item There are three non-collinear points. 
\end{enumerate}

\item A \textbf{projective plane} is a partial plane satisfying the following axioms:
\begin{enumerate}[$(i)$]
\item Every two distinct lines intersect in a point.
\item Every two distinct points are contained in a line.
\item There are four distinct points such that no three are collinear.
\end{enumerate}
\end{enumerate}
\end{definition}

We  write maps between partial planes using the notation $\Phi\colon (P,L)\to (P',L')$. This should be interpreted as saying that $\Phi$ is a function on the domain $P\sqcup L$ with $\Phi(P)\seq P'$ and $\Phi(L)\seq L'$.

\begin{definition}
Suppose $(P,L)$ and $(P',L')$ are partial planes. An \textbf{embedding} from $(P,L)$ to $(P',L')$ is an injective map $\Phi\colon (P,L)\to (P',L')$ such that given $p\in P$ and $\ell\in L$, if $p\in\ell$ then  $\Phi(p)\in\Phi(\ell)$. 
\end{definition}

\begin{remark}\label{rem:strong}
It is also natural to consider embeddings of partial planes that are \emph{strong} in the sense that the reverse implication also holds, i.e., if $\Phi(p)\in \Phi(\ell)$ then $p\in\ell$. In our setting, this property automatically holds for any embedding as long as the initial partial plane is sufficiently nontrivial. Precisely, given a partial plane $(P,L)$, if all lines are nonempty and  every two distinct points are contained in a line, then any embedding from $(P,L)$ to another partial plane is automatically strong by an easy exercise (see also the proof of \cite[Lemma 1]{MW}). Since any finite partial plane  strongly embeds in such a nontrivial partial plane, it follows that in Theorem \ref{thm:main} one can assume the  embedding is strong. 
\end{remark}

Next we recall the relationship between affine planes and their projective completions.

\begin{remark}\label{rem:proj}
Every affine plane $(P,L)$ strongly embeds in a projective plane $(P',L')$, called the \emph{projective completion} of $(P,L)$, with the property that $P'\backslash P$ forms a single line $\ell_\infty$ (called the ``line at infinity"). Thus $(P,L)$ can be recovered from $(P',L')$ by deleting $\ell_\infty$ and its
points, and restricting each remaining line to $P$. The projective completion of $(P,L)$ is unique up to a unique isomorphism fixing $(P,L)$ pointwise. See, e.g., \cite[Remark 14.3.7]{MP}.
\end{remark}

By the previous remark, we see that in order to give a positive answer to Question \ref{ques:EW}, it suffices to show that every finite  partial plane embeds in a finite affine plane.  Recall that Theorem \ref{thm:main} asserts precisely this conclusion, together with the additional information that the affine plane is obtained from a certain algebraic structure, which we discuss next.

\subsection{Affine planes coordinatized by presemifields}\label{sec:semi}

A finite \emph{presemifield} is a structure $(F,+,\ast)$ on a finite set $F$, where $+$ and $\ast$ are binary operations satisfying the following axioms:
\begin{enumerate}[(1)]
\item $F$ contains an element $0$ making $(F,+,0)$ a nontrivial abelian group\footnote{The standard definition typically does not assume nontriviality or that $+$ is commutative. We make the first assumption for convenience. The second follows from the other axioms (see \cite[p. 185]{Knuth1965}).}, 
\item $(F^\times,\ast)$ is a quasigroup\footnote{A quasigroup is a set with a binary operation $\ast$ such that for any $a,b$ the equations $a \ast x = b$ and $x \ast a =b$ each have exactly one solution in the unknown $x$.}, and 
\item $\ast$ satisfies distributivity with $+$ on the left and right. 
\end{enumerate}
A presemifield $(F,+,\ast)$ is a \emph{semifield} if $(F^\times,\ast)$ also has a two-sided identity. Thus a semifield is a non-associative division ring. If $(F,+,\ast)$ is a  presemifield, then $(F,+)$ is the additive group of a finite field \cite[\S 2.4]{Knuth1965}. 

\begin{definition}
Let $\cF=(F,+,\ast)$ be a presemifield. The \textbf{affine plane coordinatized by $\cF$} is the affine plane $\A(\cF)=(P,L)$ where $P=F\times F$ and $L$ is the set of lines defined by either $x=c$ for $c\in F$ or $y=x\ast m+b$ for $m,b\in F$.
\end{definition}

At this point, the reader may recall that Theorem \ref{thm:main} spoke of affine planes coordinatized by \emph{semifields} rather than presemifields. This difference is entirely cosmetic, as we now explain.

Two presemifields $(F,+,\ast)$ and $(F,+,\star)$ on the same additive group $(F,+)$ are \emph{isotopic} if there are additive isomorphisms $A,B,C\colon (F,+)\to (F,+)$ such that for all $x,y\in F$, 
\[
A(x\ast y)=B(x)\star C(y).
\]
In this case, the triple $(A,B,C)$ is called an \emph{isotopism}.

\begin{fact}\label{fact:isotopic}
Any presemifield $\cF=(F,+,\ast)$ is  isotopic to a semifield $\cF'=(F,+,\star)$. Moreover, the associated isotopism $(A,B,C)$ induces an isomorphism of the affine planes $\A(\cF)$ and $\A(\cF')$, which sends the point $(x,y)$ to $(B(x),A(y))$, the line $x=c$ to $x=B(c)$, and the line $y=x\ast m+b$ to $y=x\star C(m)+A(b)$. 
\end{fact}

\subsection{Some trace properties}\label{sec:trace}

In this section we recall some properties of trace maps of finite fields. Let $F\seq K$ be an extension of finite fields. The associated \emph{trace} $\Tr_{K/F}$ on $K$ is the map
\[
\Tr_{K/F}(\alpha)=\alpha+\alpha^q+\alpha^{q^2}+\ldots+\alpha^{q^{n-1}},
\]
where $\alpha\in K$, $q=|F|$, and $n=[K:F]$.\footnote{Equivalently, $\Tr_{K/F}(\alpha)=\sum_\sigma \sigma(\alpha)$ where $\sigma$ ranges over $\Gal(K/F)$.} From the definition, one can  derive the following standard properties. 

\begin{fact}\label{fact:trace}
Let $F\seq K$ be an extension of finite fields of characteristic $p$.
\begin{enumerate}[$(a)$]
\item $\Tr_{K/F}$ is an $F$-linear map from $K$ to $F$.
\item If $a\in F$ then $\Tr_{K/F}(a)=[K:F]a$. 
\item For any $\alpha\in K$, $\Tr_{K/F}(\alpha^p)=\Tr_{K/F}(\alpha)^p$. 
\item If $L$ is a finite field containing $K$, then $\Tr_{L/F}=\Tr_{K/F}\circ \Tr_{L/K}$.
\end{enumerate}
\end{fact}

Parts $(a)$, $(b)$, and $(c)$ are immediate. (Note that in part $(a)$, any value of $\Tr_{K/F}$ is a root of $X^q-X$, hence lies in $F$.)  Part $(d)$ can be computed directly, or see  \cite[VI.\S5 Theorem 5.1]{LangAlgebra} for a more general statement.

\subsection{Kantor-Williams presemifields}\label{sec:KW}

We now define the specific presemifields constructed by Kantor and Williams \cite{KW} that we will use in the proof of the main result. 

\begin{definition}\label{def:KWm}
Let $\bar{K}=(K_1,\ldots,K_t,F)$ be a tuple of finite fields of characteristic $2$ such that $K_1\subsetneq\ldots\subsetneq K_t\subsetneq F$ and $[F:K_1]$ is odd. For $1\leq i\leq t$, let $\Tr_i=\Tr_{F/K_i}$. Fix also a tuple $\bar{\omega}=(\omega_1,\ldots,\omega_t)$ of elements of $F$. Define a binary operation $\ast_{\bar{K},\bar{\omega}}$ on $F$ where, given $x,y\in F$,
\begin{equation}\label{eq:KW}
x\ast_{\bar{K},\bar{\omega}} y=xy^2+\sum_{i=1}^t(y\Tr_i(\omega_ix)+\omega_i\Tr_i(xy)).
\end{equation}
\end{definition}

\begin{lemma}[Kantor-Williams \cite{KW}]\label{lem:KW}
If $\bar{K}$ and $\bar{\omega}$ are as in Definition \ref{def:KWm}, then $(F,+,\ast_{\bar{K},\bar{\omega}})$ is a presemifield.
\end{lemma}
\begin{proof}[Explanation]
We first note that our definition of $\ast_{\bar K,\bar\omega}$ is a special case of the operation in \cite[Proposition 2.19]{KW}. Specifically, in the notation of that result, set $n=t$, $F_0=F$, and, for $1\leq i\leq t$, set $F_i=K_{t+1-i}$, $\lambda_i=1$, and $\zeta_i=\omega_{t+1-i}$. Then $[F:F_t]=[F:K_1]$ is odd, and the trace $T_i$ in \cite[Proposition 2.19]{KW} is $\Tr_{t+1-i}$. Also, in the displayed equation of \cite[Proposition 2.19]{KW}, we have $c_0=\ldots=c_t=1$ and thus the $i^{\text{th}}$ summand in the first indexed sum of this equation is
$yT_i(xy)+yT_i(xy)=0$. Reversing the order of the second indexed sum in the equation then yields the indexed sum in our definition of  $\ast_{\bar K,\bar\omega}$.

We can now apply \cite[Proposition 2.19]{KW} to  conclude that $\ast_{\bar K,\bar\omega}$ has no zero divisors. Moreover, $\ast_{\bar K,\bar\omega}$ is additive in each variable by additivity of trace maps and the identity $(x+y)^2=x^2+y^2$. By distributivity and the absence of zero divisors, it follows that for a fixed $a\in F^\times$, $a \ast_{\bar K,\bar\omega} x$ and $x \ast_{\bar K,\bar\omega}a$ are injective maps from $F$ to $F$, and hence bijective since $F$ is finite. This shows
that $(F,+,\ast_{\bar{K},\bar{\omega}})$ is a presemifield.
\end{proof}

We call  $(F,+,\ast_{\bar{K},\bar{\omega}})$ the \emph{Kantor-Williams presemifield induced by $\bar{K}$ and $\bar{\omega}$}. Let us discuss some of the intuition and history behind this construction. Recall that an affine plane coordinatized by a finite field always satisfies Desargues's axiom. This is a ``high symmetry" condition equivalent to saying that some subgroup of the automorphism group acts sharply transitively on ordered triples of noncollinear points (see \cite[Corollary 2.3]{GvM} and \cite[Theorem 2]{Kantor1985Homogeneous}). In \cite{Kantor1982KerdockI}, Kantor studied the $t=1$ and $\omega_1=1$ case of (\ref{eq:KW}), namely a single extension $K\subsetneq F$ with 
\[
x\ast y=xy^2+y\Tr_{F/K}(x)+\Tr_{F/K}(xy),
\]
and showed that this produces a presemifield with a non-Desarguesian affine plane when $|F|>8$ (see also \cite[Remark 3.6]{KW} for details). This idea was later connected to a similar  construction from earlier work of Knuth \cite{Knuth1965Class}; see  \cite[\S6, Remark 7]{Kantor2003Commutative}. Kantor and Williams then iterate this process along a tower of field extensions, and incorporate the parameters $\bar{\omega}$, in order to construct affine semifield planes that are very far from Desarguesian in a precise sense related to restricting the size of the automorphism group (see \cite[Theorem 4.16$(ii)$]{KW}).

\section{Main result}\label{sec:proof}

Recall that by the discussion around Remark \ref{rem:proj} and Fact \ref{fact:isotopic}, in order to prove Theorem \ref{thm:main} it suffices to show that every finite  partial plane embeds in the affine plane coordinatized by a finite presemifield of characteristic 2. For convenience in the proof, we will focus on partial planes satisfying some initial richness conditions. In particular, we say that a partial plane $(P,L)$ is \emph{rich}\footnote{In \cite{Moorhouse2017}, Moorhouse uses the term \emph{linear space} what we call rich partial planes.} if
\begin{enumerate}
\item $|P|\geq 2$, 
\item $|\ell|\geq 2$ for all $\ell\in L$, and
\item for all distinct $p,q\in P$ there is some (necessarily unique) $\ell\in L$ with $p,q\in\ell$.
\end{enumerate}
It is straightforward to show that any finite partial plane embeds in a finite rich partial plane. Therefore, in the context of Theorem \ref{thm:main}, it suffices to assume the initial partial plane is rich. With this discussion in mind, we now state  the precise result that  yields Theorem \ref{thm:main}. 

\begin{theorem}\label{thm:main2}
Let $(P,L)$ be a finite rich partial plane. Then $(P,L)$  embeds in the affine plane coordinatized by a Kantor-Williams presemifield of characteristic 2.

More precisely, setting $n=|P|$ and $t=|I(P,L)|$, this presemifield has the form $(F,+,\ast_{\bar{K},\bar{\omega}})$ where $\bar{K}=(K_1,\ldots,K_t,F)$ with $K_1=\F_2$, $[K_{i+1}:K_i]=3$ for $1\leq i<t$, and $[F:K_t]=3^n$.
\end{theorem}

Before starting the proof, we informally discuss the strategy. First, we use the initial tower $K_1\subsetneq \ldots\subsetneq K_t$ of degree $3$ extensions to define a labeling of $I(P,L)$ by nonzero elements $s_1,\ldots,s_t$ chosen from the kernels of various traces along the tower. These will allow us to zero out certain initial segments of summations involving traces (see Claim \ref{cl:OP}). 

We will then move to the final extension $K_t\seq F$, which has degree $3^n$. This degree is large enough to admit a $K_t$-linearly independent set $B$ in $F$ of size $n=|P|$ with the property that the set of products of elements in $B$ is still linearly independent over $K_t$ (these products are the elements $w_{p,q}$ defined before Claim \ref{cl:ids}). The same coding mechanism also appears in work of Roth, Raviv, and Tamo \cite[Lemma 22]{RothRavivTamo2018}, where Sidon sets are used to construct linearly independent elements in finite fields with linearly independent products. (In our case the Sidon set is $\{1,3,\ldots,3^{n-1}\}$.)

Next we use the non-degeneracy of trace pairing maps (see Claim \ref{cl:pick}) to code our initial partial plane $(P,L)$ by elements $(x_p)_{p\in P}$, $(y_p)_{p\in P}$, $(m_\ell)_{\ell\in L}$, and $(b_\ell)_{\ell\in L}$ of $F$ with specifically chosen $\Tr_{F/K_t}$-values (see Claim \ref{cl:ids}). The parameters $\omega_1,\ldots,\omega_t$ are also defined from these elements. Altogether, these choices  ensure that  every incidence $p\in\ell$ in $(P,L)$ leads to an incidence $y_p=x_p\ast_{\bar{K},\bar{\omega}} m_\ell+b_\ell$ in $\A(F,+,\ast_{\bar{K},\bar{\omega}})$. This yields the desired embedding of $(P,L)$ in $\A(F,+,\ast_{\bar{K},\bar{\omega}})$. 

We now give the proof.

\begin{proof}[Proof of Theorem \ref{thm:main2}]
Set $n=|P|$. Without loss of generality, we assume $P=[n]$. Let $I=I(P,L)$ and let $t=|I|$. Note that $t\geq 1$ since $(P,L)$ is rich. For distinct $p,q\in P$, we let $\ell(p,q)$ denote the unique line containing $p$ and $q$.

Let $\bar{K}=(K_1,\ldots,K_t,F)$ be the tuple of fields from the theorem statement, i.e., $K_1=\F_2$, $[K_{i+1}:K_i]=3$ for $1\leq i<t$, and $[F:K_t]=3^n$.
 We are going to first define a labeling of $P\times L$ by elements of $K_t$. 

For $1\leq i\leq j\leq t$, let $\Tr_{i,j}=\Tr_{K_j/K_i}$. We will frequently use the fact that each $\Tr_{i,j}$ restricts to the identity on $K_i$; indeed,   since $[K_j:K_i]$ is odd and we work in characteristic $2$, this holds  by Fact \ref{fact:trace}$(b)$.

With Fact \ref{fact:trace}$(a)$ in mind, we have that for any $1<i\leq t$,
\[
\dim_{K_{i-1}}(\ker\Tr_{i-1,i})=\dim_{K_{i-1}}(K_i)-\dim_{K_{i-1}}(K_{i-1})=3-1=2,
\]
and so we may choose a nonzero element $s_i\in\ker\Tr_{i-1,i}$.   Set $s_1=1$.

\begin{claim}\label{cl:OP}
Given $1\leq i,j\leq t$,
\[
\Tr_{i,t}(s_j)=\begin{cases} 
s_j & \text{if $j\leq i$,}\\
0 & \text{if $j>i$.} 
\end{cases}
\]
\end{claim}
\begin{claimproof}
If $j\leq i$ then $s_j\in K_i$ and hence $\Tr_{i,t}(s_j)=s_j$. On the other hand, if $j>i$ then, since $s_j\in\ker\Tr_{j-1,j}$, we have (using Fact \ref{fact:trace}$(d)$)
\[
\Tr_{i,t}(s_j)=\Tr_{i,j-1}(\Tr_{j-1,j}(\Tr_{j,t}(s_j)))=\Tr_{i,j-1}(\Tr_{j-1,j}(s_j))=\Tr_{i,j-1}(0)=0.\qedhere
\]
\end{claimproof}

We now define the labeling of $P\times L$ by elements $s_{p,\ell}$ of $K_t$. Recall that $t=|I|$, so we can assign to each $(p,\ell)\in I$ a unique \emph{index} $i\in [t]$ (via an arbitrarily chosen bijection from $I$ to $[t]$). Now, for $(p,\ell)\in I$, let $s_{p,\ell}=s_i$ where $i$ is the index of $(p,\ell)$. Otherwise, for $(p,\ell)\not\in I$, let $s_{p,\ell}=0$. So the incidences in $I$ are labeled  by $s_1,\ldots,s_t$ according to the fixed indexing of $I$, while non-incidences in $P\times L$ are all labeled $0$.

Now, for $1\leq i\leq t$, let $\Tr_i=\Tr_{F/K_i}$.

\begin{claim}\label{cl:pick}
If $v_1,\ldots,v_k\in F$ are $K_t$-linearly independent then, for any $c_1,\ldots,c_k\in K_t$ there is some $z\in F$ such that $\Tr_t(v_iz)=c_i$ for all $1\leq i\leq k$. 
\end{claim}
\begin{claimproof}
Without loss of generality, $v_1,\ldots,v_k$ is a basis for $F$ over $K_t$. By \cite[Theorem 5.1.3]{MP}, there is a $K_t$-basis $v'_1,\ldots,v'_k$ of $F$ such that for $1\leq i,j\leq k$, $\Tr_t(v_iv'_j)$ is $0$ if $i\neq j$ and $1$ if $i=j$. Now $z=\sum_{j=1}^k c_jv'_j$ is as desired. 
\end{claimproof}

Fix $\theta\in F$ with $\deg(\theta/K_t)=3^n$. 
Given $p,q\in P$, define
\[
a_{p,q}=\begin{cases}
0 & \text{if $p=q$,}\\
s_{p,\ell(p,q)} & \text{if $p\neq q$}
\end{cases}
\quad \quad \text{and}\quad \quad w_{p,q}=\theta^{3^{p-1}}\theta^{3^{q-1}}.
\]
Since the sums $3^{p-1}+3^{q-1}$ for $p\leq q$ are pairwise distinct and less than $3^n=\deg(\theta/K_t)$, it follows that the tuple $\bar{w}=(w_{p,q}:p,q\in P,~p\leq q)$ is linearly independent over $K_t$.

\begin{claim}\label{cl:ids}
There are  sequences $(x_p)_{p\in P}$, $(y_p)_{p\in P}$, $(b_\ell)_{\ell\in L}$, and $(m_\ell)_{\ell\in L}$ from $F$ satisfying the following identities:
\begin{enumerate}[$(i)$]
\item For all $p\in P$, $x_p=w_{p,p}$.
\item For all $p,q\in P$, $\Tr_t(x_py_q)=a^2_{p,q}$.
\item For all $p\in P$ and $\ell\in L$, $\Tr_t(x_pb_\ell)=s_{p,\ell}^2$.
\item For all $p\in P$ and $\ell\in L$, $\Tr_t(x_pm_\ell)=s_{p,\ell}$.
\item For all $p\in P$, $\ell\in L$, and $q\in\ell$, $\Tr_t(w_{p,q}m_\ell)=a_{p,q}+s_{p,\ell}.$
\end{enumerate}
\end{claim}
\begin{claimproof}
First, for $p\in P$, set $x_p=w_{p,p}$.  This provides $(i)$. 

For the remaining elements, we will apply Claim \ref{cl:pick} to various subtuples of $\bar{w}$. First, for each $q\in P$,  use the tuple  $(x_p:p\in P)$ to choose  $y_q\in F$ such that $\Tr_t(x_py_q)=a_{p,q}^2$ for all $p\in P$. This provides $(ii)$. Next, for each $\ell\in L$, use $(x_p:p\in P)$ to choose $b_\ell\in F$ such that $\Tr_t(x_pb_\ell)=s^2_{p,\ell}$ for all $p\in P$. This provides $(iii)$. 

Finally, we will simultaneously obtain $(m_\ell)_{\ell\in L}$ satisfying $(iv)$ and $(v)$. Fix $\ell\in L$. By Claim \ref{cl:pick} applied to $\bar{w}$, there is some $m_\ell\in F$ such that for $p,q\in P$ with $p\leq q$, we have
\[
\Tr_t(w_{p,q}m_\ell)=\begin{cases}
a_{p,q}+s_{p,\ell} & \text{if $q\in \ell$,}\\
a_{q,p}+s_{q,\ell} & \text{if $q\not\in\ell$.}
\end{cases}
\]
Then $(iv)$ holds since, for any $p\in P$, we have 
\[
\Tr_t(x_pm_\ell)=\Tr_t(w_{p,p}m_\ell)=a_{p,p}+s_{p,\ell}=s_{p,\ell}.
\]
Toward verifying $(v)$, fix $p\in P$ and $q\in\ell$. We want to show
\begin{equation}\label{eq:Trwpq}
\Tr_t(w_{p,q}m_\ell)=a_{p,q}+s_{p,\ell}.
\end{equation}
If $p\leq q$ then (\ref{eq:Trwpq}) holds by choice of $m_\ell$. So assume $q<p$. If $p\not\in \ell$ then
\[
\Tr_t(w_{p,q}m_\ell)=\Tr_t(w_{q,p}m_\ell)=a_{p,q}+s_{p,\ell},
\]
which confirms (\ref{eq:Trwpq}). So assume $p\in\ell$. Then $\ell=\ell(p,q)$ and thus
\[
\Tr_t(w_{p,q}m_\ell)=\Tr_t(w_{q,p}m_\ell)=a_{q,p}+s_{q,\ell}=s_{q,\ell}+s_{q,\ell}=0=s_{p,\ell}+s_{p,\ell}=a_{p,q}+s_{p,\ell},
\]
which confirms (\ref{eq:Trwpq}).
\end{claimproof}

Now, for $1\leq i\leq t$, take $(p,\ell)\in I$ with index $i$ and set
\[
d_i=\frac{y_p+b_\ell+x_pm^2_\ell}{s_i}.
\]
Define $\omega_1,\ldots,\omega_t$ so that $\omega_i=d_i-d_{i+1}$ if $i<t$ and $\omega_t=d_t$. 

We now consider the Kantor-Williams presemifield $\cF=(F,+,\ast_{\bar{K},\bar{\omega}})$. To ease notation, we write $\ast$ rather than $\ast_{\bar{K},\bar{\omega}}$. Define $\Phi\colon (P,L)\to \A(\cF)$ such that given $p\in P$ and $\ell\in L$, $\Phi(p)=(x_p,y_p)$ and $\Phi(\ell)$ is the line  defined by $y=x\ast m_\ell+b_\ell$, which we denote $\lambda(m_\ell,b_\ell)$. We will show that $\Phi$ is an embedding of partial planes, which will establish the theorem.

First we prove a technical claim that will allow us to control the first summand in the indexed sum from  (\ref{eq:KW}). 

\begin{claim}\label{cl:omega0}
If $p\in P$ and $1\leq i\leq t$ then $\Tr_{i}(\omega_ix_p)=0$.
\end{claim}
\begin{claimproof}
Fix $p\in P$. Note that if $1\leq i\leq t$, then
\[
\Tr_i(\omega_ix_p)=\Tr_{i,t}(\Tr_t(\omega_ix_p)).
\]
By choice of $\omega_1,\ldots,\omega_t$, it suffices to show that $\Tr_t(d_ix_p)=0$ for all $1\leq i\leq t$. So fix $1\leq i\leq t$ and choose $(q,\ell)\in I$ of index $i$. Then (using Fact \ref{fact:trace}$(c)$)
\begin{align*}
s_i\Tr_t(d_ix_p) &= \Tr_t(x_py_q)+\Tr_t(x_pb_\ell)+\Tr_t(x_px_qm^2_\ell)\\
&= a^2_{p,q}+s^2_{p,\ell}+\Tr_t(w_{p,p}w_{q,q}m_\ell^2)\\
&= a_{p,q}^2+s_{p,\ell}^2+\Tr_t((w_{p,q}m_\ell)^2)\\
&= (a_{p,q}+s_{p,\ell}+\Tr_t(w_{p,q}m_\ell))^2\\
&= (a_{p,q}+s_{p,\ell}+a_{p,q}+s_{p,\ell})^2\\
&= 0.\qedhere
\end{align*}
\end{claimproof}

We now prove that $\Phi$ is an embedding, starting with injectivity.  Recall that $(x_p:p\in P)$ is linearly independent over $K_t$, so in particular $\Phi$ is injective on $P$. To check injectivity of $\Phi$ on $L$, fix distinct lines $\ell,\ell'\in L$. Since all lines in $L$ have at least two points, there is some $p\in\ell\backslash \ell'$. By Claim \ref{cl:ids}$(iv)$,
\[
\Tr_t(x_pm_\ell)=s_{p,\ell}\neq 0\quad\text{and}\quad \Tr_t(x_pm_{\ell'})=s_{p,\ell'}=0.
\]
Therefore $m_\ell\neq m_{\ell'}$, which implies $\lambda(m_\ell,b_\ell)\neq \lambda(m_{\ell'},b_{\ell'})$.

Finally, we show that $\Phi$ preserves incidences. 
Fix $p\in P$ and $\ell\in L$ with $p\in\ell$. Let $j\in [t]$ be the index of $(p,\ell)$. Then
\begin{align*}
x_p\ast m_\ell &= x_pm_\ell^2+\sum_{i=1}^t(m_\ell \Tr_i(\omega_ix_p)+\omega_i\Tr_i(x_pm_\ell)) & \text{(definition of $\ast$)}\\
&= x_pm^2_\ell+\sum_{i=1}^t\omega_i\Tr_i(x_pm_\ell) & \text{(Claim \ref{cl:omega0})}\\ &=x_pm^2_\ell+\sum_{i=1}^t\omega_i \Tr_{i,t}(\Tr_t(x_pm_\ell)) & \text{(Fact \ref{fact:trace}$(d)$)}\\
&= x_pm^2_\ell+\sum_{i=1}^t\omega_i\Tr_{i,t}(s_j) & \text{(Claim \ref{cl:ids}$(iv)$ and  $s_{p,\ell}=s_j$)}\\
&= x_pm^2_\ell+s_j\sum_{i=j}^t\omega_i & \text{(Claim \ref{cl:OP})}\\
&= x_pm_\ell^2+s_jd_j & \text{(definition of $\omega_i$)}\\
&= y_p+b_\ell. & \text{(definition of $d_j$)}
\end{align*}
Therefore $y_p=x_p\ast m_\ell+b_\ell$, i.e., $(x_p,y_p)\in\lambda(m_\ell,b_\ell)$, i.e., $\Phi(p)\in\Phi(\ell)$.  
\end{proof}

 Theorem \ref{thm:main2} also provides a bound on the order of the affine plane in Theorem \ref{thm:main}. 

\begin{corollary}\label{cor:orderbound}
Suppose $(P,L)$ is a finite partial plane with $n=|P|\geq 2$.  Then $(P,L)$ embeds in an affine plane of order at most $2^{3^{n^2-1}}$. 
\end{corollary}
\begin{proof}
Let $L_0\seq L$ be obtained by removing all lines with at most one point. Then $(P,L_0)$ (strongly) embeds in a rich partial plane $(P,L^*)$ on the same point set by adding any missing connecting lines for distinct points in  $P$. Apply Theorem \ref{thm:main2} to obtain an embedding $\Phi \colon (P,L^*)\to \A(\cF)$, where $\cF=(F,+,\ast_{\bar{K},\bar{\omega}})$ for some $\bar{K}=(K_1,\ldots,K_t,F)$ satisfying
\[
t=|I(P,L^*)|,\quad K_1=\F_2, \quad [K_{i+1}:K_i]=3 \text{ for all $1\leq i<t$,}\quad\text{and}\quad [F:K_t]=3^n.
\]
The order of $\A(\cF)$ is $|F|=2^{3^{n+t-1}}$.  Note that a line $\ell\in L^*$ contains $|\ell|(|\ell|-1)$ ordered pairs of distinct points. Moreover every ordered pair of distinct points in $P$ lies on exactly one $\ell\in L^*$.  Since every line has size at least $2$, we therefore have
\[
t=\sum_{\ell\in L^*}|\ell| \leq \sum_{\ell\in L^*}|\ell|(|\ell|-1) =n(n-1).
\]
Altogether, $|F|=2^{3^{n+t-1}}\leq  2^{3^{n^2-1}}$.

Finally, we note that $\Phi$ extends to an embedding of $(P,L\cup L^*)$ in $\A(\cF)$,  which then restricts to an embedding of $(P,L)$ in $\A(\cF)$. Indeed, from the proof of Theorem \ref{thm:main}, we see that the image of $\Phi$ does not involve any vertical lines $x=c$ for $c\in F$. Thus any singleton line $\{p\}\in L\backslash L_0$ can be sent to the line $x=x_p$ in $\A(\cF)$, where $\Phi(p)=(x_p,y_p)$ (recall that in the proof of Theorem \ref{thm:main2}, the sequence $(x_p)_{p\in P}$ is injective). Moreover, if $L$ contains the empty line, then it can be sent to $x=c$ for any $c\in F\backslash \{x_p:p\in P\}$ (note $|F|>n$). 
\end{proof}

 It is worth pointing out that Evans'  \cite{Evans1960} formulation of Question \ref{ques:EW} further asks for the minimum such order possible, which is an interesting problem.

\section{Consequences}\label{sec:app}

\subsection{Welsh's problem}\label{sec:Welsh}

In this section, we explain how  the above work leads to a resolution of the following question.

\begin{question}[Welsh 1976]
Is every finite simple rank-three matroid a restriction of a finite projective plane?
\end{question}

This question comes from an open problem appearing in a list of exercises given by Welsh (see \cite[\S 12.1, Exercise 6]{Welsh1976}). Welsh formulates the problem in the language of lattices.\footnote{It appears that  Welsh intended to write ``join subsemilattice" rather than ``sublattice".} The matroid formulation is stated by Wanner and Ziegler \cite[p. 342]{WannerZiegler1991} and by Oxley \cite[Problem 15.9.2]{Oxley2011}.\footnote{It appears that Oxley incorrectly cites an earlier 1971 paper \cite{Welsh1971} of Welsh  rather than \cite{Welsh1976}.} Using Theorem \ref{thm:main2}, we obtain the following positive answer.

\begin{corollary}
Every finite simple rank-three matroid on $n$ points is a restriction of a finite projective plane of order at most $2^{3^{n^2-1}}$. 
\end{corollary}

\begin{proof}
Let $M$ be such a matroid. We define a partial plane $(P,L)$ as follows. Let $P$ be the set of points in $M$ and let $L$ be the collection of sets of the form $\text{cl}_M(p,q)$ for distinct $p,q\in P$. By \cite[Proposition 1.5.6]{Oxley2011}, $(P,L)$ is a rich partial plane and, given distinct $p,q\in P$, the unique line $\ell(p,q)$ containing $p$ and $q$ is precisely $\text{cl}_M(p,q)$. Moreover, a third point $r$ is on $\ell(p,q)$ if and only if the set  $\{p,q,r\}$ is dependent in $M$.

By Theorem \ref{thm:main2}, there is an embedding $\Phi\colon(P,L)\to\A(\cF)$ where $\cF=(F,+,\ast_{\bar{K},\bar{\omega}})$ is the Kantor-Williams presemifield induced by $\bar{K}$ and $\bar{\omega}$ as in the statement of the theorem. Note that a rich partial plane is nontrivial in the sense discussed in Remark \ref{rem:strong}, and hence $\Phi$ is a strong embedding.

Let $\P(\cF)$ be the projective completion of $\A(\cF)$. For distinct $p,q\in P$, the line $\Phi(\ell(p,q))$ extends to the unique projective line through $\Phi(p)$ and $\Phi(q)$. Since $\Phi$ is strong and its image points are affine, this line contains an image point $\Phi(r)$ if and only if $r\in\ell(p,q)$. Thus $M$ is isomorphic to the matroid of $\P(\cF)$ restricted to $\Phi(P)$. Recall that, in general, the order of an affine plane coincides with the order of its projective completion (see \cite[Remarks 14.3.2 and 14.3.7]{MP}). As in Corollary \ref{cor:orderbound}, this order is at most $2^{3^{n^2-1}}$. 
\end{proof}

\subsection{A conjecture of Moorhouse and Williford}

A \emph{translation plane} is an affine plane satisfying the \emph{little Desargues axiom}, which says that for any three distinct parallel lines $\ell(p_1,q_1)$, $\ell(p_2,q_2)$, and $\ell(p_3,q_3)$,  if $\ell(p_1,p_2)$ is parallel to $\ell(q_1,q_2)$, and $\ell(p_2,p_3)$ is parallel to $\ell(q_2,q_3)$, then $\ell(p_1,p_3)$ is parallel to $\ell(q_1,q_3)$. In \cite[Conjecture 1]{MW}, Moorhouse and Williford conjecture that every finite partial plane strongly embeds in a finite translation plane. It is worth noting that they use an alternate definition of translation plane involving a notion of ``translation", which we  omit for the sake of simplicity. The equivalence between their definition and ours follows from \cite[Theorem 6.21]{Casse2006}. In \cite[Theorem 1]{MW}, Moorhouse and Williford show that every finite partial plane strongly embeds in a weaker type of incidence structure called a ``translation net". Translation nets satisfy Euclid's parallel axiom, but may fail to have connecting lines for all pairs of points. 

Note that since translation planes are affine, the previous conjecture is stronger than a positive answer to the Erd\H{o}s-Evans-Welsh question. However, Hall \cite[Theorem 6.3]{Hall1943} showed that affine planes coordinatized by semifields are translation planes (see  also \cite[Theorem 5.9]{Hall1943} and the discussion in \cite[\S 2.2]{KW}). Therefore, Theorem \ref{thm:main} confirms Moorhouse and Williford's conjecture:

\begin{corollary}
Every finite partial plane embeds in a finite translation plane.
\end{corollary}

In fact, Kantor and Williams \cite{KW} explicitly discuss the translation planes coordinatized by their presemifields (see equation (1.2) on p. 897).

\subsection{A prime model for the generic theory of projective planes}

In \cite{CK}, the first author and Kruckman studied the complete first-order theory $T_{2,2}$ of existentially closed projective planes. The combinatorial setting of \cite{CK} used a slightly different approach of viewing partial planes as two-sorted bipartite graphs $(P,L;I)$ with $I\seq P\times L$ the incidence relation. This differs from our setting only in that one could have distinct $\ell,\ell'\in L$ which are either both incident to no points or both incident to the same point (and no others).

One of the main results of  \cite{CK} is that the theory $T_{2,2}$ has a prime model if and only if Question \ref{ques:EW} has a positive answer. So we have the following corollary.

\begin{corollary}
The theory $T_{2,2}$ of existentially closed projective planes has a prime model.
\end{corollary}

It was also shown in \cite{CK} that $T_{2,2}$ has no countable saturated model, hence it has continuum many countable models. Thus the previous result establishes a canonical countable model of the theory. This opens the possibility for other interesting lines of research, such as properties of the automorphism group of this model. 

\begin{remark}
The theory $T_{2,2}$ is identified in \cite{CK} as the generic theory of $K_{2,2}$-free bipartite graphs. Most of the results in \cite{CK} are actually about the more general class of generic theories $T_{m,n}$ of $K_{m,n}$-free bipartite graphs for $m,n\geq 1$. Question \ref{ques:EW} has a natural formulation as an analogous embedding problem for arbitrary $m,n$; see \cite[Question 3.5]{CK}. Let us refer to this question as EEW$_{m,n}$. When $m$ or $n$ is $1$, EEW$_{m,n}$ has a positive answer by easy arguments (and in fact in these cases $T_{m,n}$ has a unique countable model). We have now provided a positive answer to EEW$_{2,2}$. For $m,n\geq 2$ and $\max\{m,n\}\geq 3$,   EEW$_{m,n}$  does not appear to be considered in the literature prior to \cite{CK}. Moreover, in \cite{CK}, we were only able to establish that a positive answer to EEW$_{m,n}$ would imply a prime model for $T_{m,n}$, but not the converse.  In a later REU project supervised by Kruckman,  Peppet \cite{Peppet2018} proved that if $m,n\geq 2$ and $\max\{m,n\}\geq 3$ then, in fact, EEW$_{m,n}$ has a \emph{negative} answer and $T_{m,n}$ has no prime model. See also  \cite{Kruckman2018Pseudoplanes} for further discussion.
\end{remark}

\bibliographystyle{amsplain}
\bibliography{research}

\end{document}